\documentclass[12pt]{amsart}

\usepackage{macros}

\author[Abdullah Al Helal]{Abdullah Al Helal\,\orcidlink{0000-0002-4609-4511}}
\title{Mapping the three-ball into the six-ball}
\date{}
\address{Department of Mathematics, Oklahoma State University, Stillwater, OK 74078-5061}
\email{ahelal@okstate.edu}


\begin{document}

\begin{abstract}
    We prove that every rational proper map from $\B_3$ to $\B_6$ 
    has degree at most two.
    The bound is sharp and improves the previously known bound of four.
    As a consequence, we obtain a complete classification of these maps up to spherical equivalence.
    Each such map is equivalent to a D'Angelo map, the generalized Whitney map, or the symmetric homogeneous quadratic map.
    The proof uses Huang's normal form for maps of maximum geometric rank and 
    two applications of an elementary orthogonality principle for families of subspaces.    
\end{abstract}

\maketitle

\section{Introduction}
\label{sec:intro}

The classification of proper holomorphic maps between domains in complex Euclidean spaces 
is a central problem in several complex variables and CR geometry. 
Even for unit balls, the problem exhibits a striking dependence on the source and target dimensions. 
In one complex dimension, the proper holomorphic self-maps of the unit disc are precisely 
the finite Blaschke products~\cite{fatou-1923-fonctions}, which may have arbitrarily high degree. 
In contrast, every proper holomorphic self-map of the unit ball $\B_n$ in $\C^n$, $n \geq 2$, is an automorphism~\cite{alexander-1977-proper,pinchuk-1975-analytic} and hence has degree one.

Throughout this paper, we assume $2 \leq n \leq N$.
For a rational map $F = P/Q$ in reduced
terms, its degree is defined by 
$\deg F = \max \set{\deg P, \deg Q}$, 
where $\deg P$ is the largest degree of all components of $P$. 
This degree is invariant under spherical equivalence,
that is,
under composition with automorphisms of the source and target balls.

A fundamental theorem of~\textcite{forstneric-1989-extending} states that 
a proper holomorphic map between balls with sufficient boundary regularity is rational and 
has degree bounded by a constant depending only on the source and target dimensions. 
This raises two closely related problems. 
For fixed $n$ and $N$, determine the sharp upper bound on the degree of rational proper maps from $\B_n$ to $\B_N$, and 
classify these maps up to spherical equivalence. 
We refer the reader to~\cite{dangelo-1993-several,dangelo-2021-rational,forstneric-1993-proper,huang-2003-semirigidity,helal-2026-degree}
and the references therein for further background.

Without restrictions on the degree or the target dimension, rational proper maps between balls exhibit considerable flexibility. Indeed, many of their components can be prescribed arbitrarily~\cite[Theorems~2.7 and 2.15]{dangelo-2021-rational}.

In low codimension, however, strong rigidity phenomena occur.
For $N \leq 2n - 2$, every such map is equivalent to the linear embedding
\cites{webster-1979-mapping,faran-1986-linearity,huang-1999-linearity}.
For $N = 2n - 1$ and $n \geq 3$, the only other map is the Whitney map~\cite{huang-2001-mapping}.
For $n \geq 4$, the classification is also known
for $N = 2n$~\cite{hamada-2005-rational}, for $N \leq 3n - 4$~\cite{huang-2006-new}, and
for $N = 3n - 3$~\cite{andrews-2016-mapping}. The degree is at most $2$ in all these cases.
Lebl~\cite{lebl-2011-normal} classified all maps of degree $2$ in every dimension.
Thus, in any range of dimensions where one can rule out 
maps of higher degree, 
the classification reduces to determining which of 
Lebl's normal forms fit in the target.

Low source dimensions behave differently,
suggesting a richer structure in these dimensions.
For $n = 2$, Faran~\cite{faran-1982-maps} found four classes of maps from $\B_2$ to $\B_3$,
of degree up to $3$,
and the sharp degree bound for maps from $\B_2$ to $\B_4$ is $5$~\cite{hu-2026-sharp}.
The case $n = 3$, $N = 6$ is the common first case $N = 2n = 3n - 3$
that the results for $n \geq 4$ leave out.
We settle this case in~\cref{thm:b3b6}.
We show that the degree bound of two persists in this exceptional dimension, 
although two additional spherical equivalence classes arise beyond the D'Angelo family.

A natural measure of complexity in this problem is the geometric rank
$\kappa_0 \in \set{0, \dots, n - 1}$ of Huang~\cite{huang-2003-semirigidity}, 
recalled in \cref{ssec:rank}.
Huang proved that
\begin{equation}
\label{eq:minimum-N}
    N \geq n + \frac{\kappa_0 (2n - \kappa_0 - 1)}{2},
\end{equation}
and that maps with $\kappa_0 < n - 1$ have a semilinearity property,
which maps of maximum rank $\kappa_0 = n - 1$ need not have.
For $n = 3$, a map of rank $2$ requires $N \geq 6$. Thus $\B_6$ is the smallest target
in which the maximum rank occurs, and this is the only rank for which \cref{thm:b3b6} was open.
In that case, Huang, Ji, and Xu~\cite{huang-2005-several} proved that $\deg F \leq 4$, and
the general estimate $\deg F \leq n + 1$ of~\cite{helal-2026-degree} for
$\kappa_0 = n - 1$ and $N = n(n+1)/2$ gives the same bound.

The bound in \cref{thm:b3b6} also agrees with a conjecture of D'Angelo,
\begin{equation}
    \deg F \leq
    \begin{cases}
        2N - 3          & \text{if } n = 2, \\
        \frac{N-1}{n-1} & \text{if } n \geq 3.
    \end{cases}
\end{equation}
These bounds hold, and are sharp, for monomial maps
\cites{dangelo-2003-sharp,lebl-2011-polynomials,lebl-2012-polynomials,brooks-2021-sum}, and
the second holds for all rational maps of geometric rank $1$~\cite{huang-2006-new}.
In general, however, the conjecture fails:
\textcite{grundmeier-2026-note} constructed polynomial proper maps
from $\B_3$ to $\B_{11}$ of degree $6$ and 
from $\B_2$ to $\B_{13}$ of degree $24$.
The best general bound we know of is
$\deg F \leq N(N-1)/(2(2n-3))$~\cite{meylan-2006-degree,dangelo-2009-complexity}.
It is therefore of interest to determine the pairs $(n, N)$ for which the conjectured bound does hold.
\Cref{thm:b3b6} shows that $(3, 6)$ is one of them.
Our main result improves the bound from $4$ to $2$ and classifies the maps.

\begin{theorem}
\label{thm:b3b6}
    Let $F \colon \B_3 \to \B_6$ be a proper holomorphic map 
    that is $C^3$-smooth up to the boundary.
    Then $F$ is rational of degree at most $2$ and 
    spherically equivalent to exactly one of the following maps,
    with a unique choice of $s$ in~\ref{thm:dangelo}.
    \begin{enumerate}
        \item \label{thm:dangelo}
    The D'Angelo map
    \[
        D_s(z_1, z_2, z_3) 
        = (z_1, z_2, \sqrt{s} z_3, 
        \sqrt{1 - s} z_1 z_3, \sqrt{1 - s} z_2 z_3, \sqrt{1 - s} z_3^2), \quad 0 \leq s \leq 1,
    \]
            \item 
    The generalized Whitney map
    \[
        W_{3, 2}(z_1, z_2, z_3) 
        = (z_1^2, \sqrt{2} z_1 z_2, z_1 z_3, z_2^2, z_2 z_3, z_3),
    \]
        \item 
    The symmetric homogeneous quadratic map
    \[
        H_2(z_1, z_2, z_3) 
        = (z_1^2, \sqrt{2} z_1 z_2, \sqrt{2} z_1 z_3, z_2^2, \sqrt{2} z_2 z_3, z_3^2).
    \]
    \end{enumerate}
\end{theorem}

Here $D_1$ is the linear embedding and 
$D_0$ is the Whitney map, padded by a zero component. 
All other maps in the list have degree $2$, 
so the degree bound is sharp.

We describe the two steps of the proof. 
The main tool is an orthogonality principle.
In half-space coordinates,
the normalized map at a point of geometric rank two restricts to the
Segre variety at the origin as
\begin{equation}    
    (z,\phi(z,0),0),    \qquad z \in \C^2.
\end{equation}
The three components of the quadratic part $v$ of $\phi(z,0)$ form a
basis of the binary quadratics. 
We first use orthogonality in $\C^2$ to show that 
$\phi(z,0)=h(z)v(z)$ 
for a holomorphic function $h$ with $h(0)=1$. 
Applying the same argument in homogeneous coordinates, 
we show that the image of every projective line lies in a projective plane 
wherever the map is defined. 
On affine lines in the Segre variety avoiding the origin, 
the three components of $h v$ already
account for this entire span. 
The remaining coordinates then force $1/h$ to be affine. 
A result of Huang and Ji \cite{huang-2001-mapping} transfers the degree estimate 
from the Segre varieties to the original map.

\textbf{Declaration on Generative AI Use}: 
The author used generative AI tools to explore mathematical arguments, check proofs, and 
assist with drafting and revising the exposition. 
The author takes full responsibility for the mathematical content and the final manuscript.

\section{Preliminaries}
\label{sec:preliminaries}

We recall the normal form and the degree estimate for $n = 3$ and $N = 6$.
For details and the general case,
see~\cite{huang-1999-linearity,huang-2003-semirigidity} and~\cite[Section~2]{helal-2026-degree}.

\subsection{The Siegel model and the basic equation}
\label{ssec:associated}

Write 
$a \cdot b = \sum_j a_j b_j$ and 
$\inner{a, b} = a \cdot \widebar b$.
The unit ball $\B_n$ is equivalent to the Siegel upper half-space
\begin{equation}    
    \bH_n = \set{(z, w) \in \C^{n-1} \times \C \suchthat \Im w > \norm{z}^2}
\end{equation}
by a Cayley transformation $\rho_n$ of degree $1$.
The half-space's boundary, the Heisenberg group $\delH_n$,
is given by
$\Im w = \norm{z}^2$.
A rational proper map $F \colon \B_n \to \B_N$
extends holomorphically across the boundary~\cite{cima-1990-boundary},
so it induces a rational CR map $\delH_n \to \delH_N$
of the same degree, which we will also denote by $F$.

The \newterm{Segre variety} of $(\zeta, \eta) \in \C^n$ is
\begin{equation}
    Q_{(\zeta, \eta)} = \set{(z, w) \suchthat w - \bar\eta = 2i \inner{z, \zeta}}.
\end{equation}
In particular, $Q_0 = \set{w = 0}$.

Write $F = (\tilde f, g)$ with $g$ the last component, and suppose that $F(0) = 0$.
Then $\Im g = \norm{\tilde f}^2$ on $\delH_n$, and by complexification
\begin{equation}
\label{eq:basic}
    \frac{g(z, w) - \overline{g(\zeta, \eta)}}{2i}
    = \inner{\tilde f(z, w), \tilde f(\zeta, \eta)}
    \qquad \text{for } (z, w) \in Q_{(\zeta, \eta)}
\end{equation}
near the origin.
The vector fields
\begin{equation}
    \cL_k = \diffp{}{{z_k}} + 2i \bar\zeta_k \diffp{}{w}, \qquad k = 1, \dots, n - 1,
\end{equation}
are tangent to $Q_{(\zeta, \eta)}$. 
Applying them to \cref{eq:basic} gives
\begin{equation}
\label{eq:basic-derivative}
    \frac{1}{2i} \cL_k g(z, w)
    = \inner{\cL_k \tilde f(z, w), \tilde f(\zeta, \eta)}
    \qquad \text{for } (z, w) \in Q_{(\zeta, \eta)}.
\end{equation}

\subsection{Geometric rank and the normal form}
\label{ssec:rank}

For $p = (z_0, w_0) \in \delH_n$, let $\sigma_p \in \Aut(\bH_n)$ be the translation
\begin{equation}
    \sigma_p(z, w) = (z + z_0, w + w_0 + 2i \inner{z, z_0}),
\end{equation}
which maps $0$ to $p$ and $Q_0$ onto $Q_p$.
Huang~\cite[Section~4]{huang-1999-linearity} showed that, for a suitable automorphism of $\bH_N$,
the composition of $F \circ \sigma_p$ with it has the form $(f, \phi, g)$ with
\begin{equation}
    f = z + \frac{i}{2} z \mathcal{A}_p w + \weightedorder(3), \quad
    \phi = \phi^{\{2\}}(z) + \weightedorder(2), \quad
    g = w + \weightedorder(4),
\end{equation}
where $z$ has weight $1$, $w$ has weight $2$, $\phi^{\{2\}}$ is homogeneous quadratic, and
$\mathcal{A}_p$ is a positive semidefinite Hermitian $(n-1) \times (n-1)$ matrix with
\begin{equation}
\label{eq:gauss}
    \inner{z \mathcal{A}_p, z} \norm{z}^2 = \norm{\phi^{\{2\}}(z)}^2.
\end{equation}
The \newterm{geometric rank} of $F$ is
$\kappa_0 = \max_{p \in \delH_n} \rank \mathcal{A}_p \in \set{0, \dots, n - 1}$.
It depends only on the spherical equivalence class of $F$
\cite[Lemma~2.2]{huang-2003-semirigidity}.

If $\kappa_0 = 2$, $n = 3$, and $N = 6$, then equality holds in \cref{eq:minimum-N}.
The rank of $\mathcal{A}_p$ is $2$ on a nonempty open subset of $\delH_3$, so
after replacing $F$ by $F \circ \sigma_q$ for some $q$, we may assume that it is $2$ for all $p$ near $0$.
The normal form of~\cite[Lemma~3.2]{huang-2003-semirigidity} then reads as follows;
see also~\cite[Corollary~2.4]{helal-2026-degree}.

\begin{proposition}
\label{prop:normal-form}
    Let $F \colon \delH_3 \to \delH_6$ be a rational CR map
    with $\rank \mathcal{A}_p = 2$ for all $p \in \delH_3$ near $0$.
    For each such $p$, there are $\gamma_p \in \Aut(\bH_3)$ and $\beta_p \in \Aut(\bH_6)$ 
    with $\gamma_p(0) = 0$ such that
    $F_p := \beta_p \circ F \circ \sigma_p \circ \gamma_p = (f, \phi, g)$
    fixes the origin and satisfies
    \begin{equation}
    \begin{split}        
        f_j &= z_j + \lambda_j z_j w + o(2), \qquad j = 1, 2, \\
        \phi &= v(z) + w\, \ell(z, w) + o(2), \\
        g &= w + o(2),
    \end{split}
    \end{equation}
    where $\ell \colon \C^3 \to \C^3$ is linear, $\lambda_j \neq 0$, and
    \begin{equation}
    \label{eq:v}
        v(z) = (\mu_{11} z_1^2,\ \mu_{12} z_1 z_2,\ \mu_{22} z_2^2),
        \qquad \mu_{jk} > 0.
    \end{equation}
\end{proposition}

Here $o(2)$ denotes terms of (unweighted) order at least $3$.
The degree of $F$ can be read off from $F_p$ on $Q_0$.

\begin{proposition}
\label{prop:segre-degree}
    In the situation of \cref{prop:normal-form}, let $K$ be a positive integer such that
    $\deg F_p|_{Q_0} \leq K$ for all $p \in \delH_3$ near $0$.
    Then $\deg F \leq K$.
\end{proposition}

\begin{proof}
    Since $\gamma_p$ fixes the origin, it preserves $Q_0$.
    Moreover, $\sigma_p$ maps $Q_0$ onto $Q_p$.
    As all the normalizing automorphisms are linear fractional,
    we have
    $\deg F_p|_{Q_0} = \deg F|_{Q_p}$.
    The claim now follows from the degree estimate in~\cite[Lemma~5.4]{huang-2001-mapping}.
\end{proof}

\section{An Orthogonality Principle}
\label{sec:ortho}

We present an orthogonality principle that
underlies both dimension estimates in our proof: 
for lines in $\C^2$ and for planes in $\C^4$.
Let $\Gr(k, V)$ denote the Grassmannian of 
$k$-dimensional subspaces of $V$.

\begin{lemma}
\label{lem:ortho}
    Let $V$ and $W$ be complex vector spaces of dimensions $2k$ and $M$, respectively, 
    equipped with nondegenerate Hermitian forms.
    If for every $E \in \Gr(k, V)$, 
    there is a complex linear subspace $S_E \subset W$
    so that
    \[
        S_E \perp S_{E^\perp}
    \]
    and
    \[
        r := \max_{E \in \Gr(k, V)}
        \dim_\C S_E
    \]
    is attained on an open dense subset of $\Gr(k, V)$, then
    \[
        2r \leq M.
    \]
\end{lemma}

\begin{proof}
    Since the Hermitian form on $V$ is nondegenerate and
    $\dim_\C V = 2k$, the map $E \mapsto E^\perp$
    is a continuous involution of $\Gr(k, V)$.
    
    Let $U$ be an open dense subset on which
    $\dim_\C S_E = r$.
    Then 
    $U^\perp := 
    \set{E^\perp \suchthat E \in U}$ 
    is also open and dense,
    so it meets $U$.
    For every $E \in U \cap U^\perp$, we get
    $
        \dim_\C S_E
        =\dim_\C S_{E^\perp} = r
    $.
    By hypothesis, $S_{E^\perp} \subset S_E^\perp$.
    The nondegeneracy of the Hermitian form on $W$ gives
    \[
        r 
        = \dim_\C S_{E^\perp}
        \leq \dim_\C S_E^\perp
        = M - r.
    \]
    Thus, $2r \leq M$.
    \end{proof}

We apply~\cref{lem:ortho} first with $(k,M) = (1,3)$ and then with $(k,M)=(2,7)$. 
The Hermitian forms in the first application are positive definite, 
while those in the second are indefinite.

\section{The Map on the Segre Variety}
\label{sec:segre-variety}

To prove our main theorem,
put $n = 3$ and $N = 6$.
Let $F$ be as in \cref{thm:b3b6}. 
We will first reduce to maximum geometric rank
and study the map $F$ on the Segre variety.
Since $6 = 3(3+1)/2$, the map $F$ is rational by \cite[Corollary 1.4]{huang-2005-several}.
If $\kappa_0 = 0$, then $F$ is spherically equivalent to a linear embedding~\cite{huang-1999-linearity}. 
If $\kappa_0 = 1$, then \cite[Corollary~1.3]{huang-2006-new} gives
\[
    \deg F \leq \frac{6-1}{3-1} = \frac{5}{2},
\]
and hence $\deg F \leq 2$.

We may therefore assume that $\kappa_0 = 2$. 
As in \cref{ssec:rank}, we may also assume
that $\rank \mathcal{A}_p = 2$ for all $p \in \delH_3$ near $0$. 

Fix a boundary point $p$ of geometric rank two and 
let $F_p = (f,\phi,g)$ be the normalized map of \cref{prop:normal-form}.

\begin{lemma}
    We have $f(z,0) = z$ and $g(z,0) = 0$.
\end{lemma}

\begin{proof}
    By~\cref{prop:normal-form}, 
    $\mathcal L_kg(0) = 2i\bar\zeta_k$ and 
    $\mathcal L_k\tilde f(0)$ is the
    $k$-th standard basis vector. 
    Setting $(z,w) = 0$ and $\eta = 0$ in~\cref{eq:basic,eq:basic-derivative}
    gives $\overline{g(\zeta,0)} = 0$
    and
    $\overline{f_k(\zeta,0)} = \bar\zeta_k$,
    respectively.
\end{proof}

By the lemma, the restriction of the normalized map to $Q_0$ is
\begin{equation}
    F_p(z,0) = (z, \phi(z,0), 0).
\end{equation}
We will show that
\begin{equation}
    \phi(z,0) = \frac{v(z)}{1 + \ell_1(z)}
\end{equation}
for some linear form $\ell_1$. 
We first establish a scalar factorization of $\phi(z,0)$, 
leaving the determination of the scalar factor to~\cref{sec:denominator}.

\subsection{Orthogonality}

Notice that $\phi(z, w)$ and hence $\phi(z, 0)$ have no terms of degree $0$ or $1$,
but have a degree-$2$ term $v(z)$, which is nonzero for any $z \neq 0$.
Decompose $\phi(z, 0)$ into the unique homogeneous expansion 
\begin{equation}
    \phi(z, 0) = \sum_{j = 2}^\infty \Phi_j(z),     \quad \Phi_2 = v,
\end{equation}
where $\Phi_j$ is homogeneous of degree $j$, that is,
$\Phi_j(cz) = c^j \Phi_j(z)$ for any $c \in \C$.

Setting $w = \eta = 0$ in \cref{eq:basic} and
using $f(z,0) = z$ and $g(z,0) = 0$, we obtain
\[
    \inner{\phi(z,0),\phi(\zeta,0)} = 0
    \qquad \text{whenever } z\perp\zeta.
\]
Since orthogonality is preserved under scalar multiplication, for sufficiently small $a, b \in \C$,
\[
    0 
    = \inner{\phi(az,0),\phi(b\zeta,0)}
    = \sum_{j,k \geq 2} a^j\bar b^k
    \inner{\Phi_j(z),\Phi_k(\zeta)}.
\]
Comparing coefficients yields
\begin{equation}
\label{eq:ortho}
    z\perp\zeta
    \implies
    \Phi_j(z)\perp\Phi_k(\zeta),
    \qquad j,k\geq2.
\end{equation}

\subsection{Scalar factorization}

\begin{proposition}
\label{prop:scalar}
    There is a holomorphic function $h$ near $0 \in \C^2$ with $h(0) = 1$ and
    \[
        \phi(z,0) = h(z) v(z).
    \]
\end{proposition}

\begin{proof}
For $z \in \C^2 \setminus \set{0}$ and $E = \C z \in \Gr(1,\C^2)$, define
\begin{equation}
    S_E := \Span_\C \set{\Phi_j(z) \suchthat j \geq2 } \subset \C^3.
\end{equation}
By homogeneity, $S_E$ is independent of the choice of the nonzero representative $z$.
By \cref{eq:ortho}, we obtain
\begin{equation}
    S_E \perp S_{E^\perp}.
\end{equation}

Put
$
    r := \max_{E \in \Gr(1, \C^2)} \dim_\C S_E
$.
By the definition of $r$, there exist indices
$j_1, \dots, j_r$ such that some $r\times r$ minor
of the matrix
\[
    \begin{bmatrix}
        \Phi_{j_1}(z)&\cdots&\Phi_{j_r}(z)
    \end{bmatrix}
\]
is a nonzero homogeneous polynomial.
Consequently, the maximum dimension is attained
on an open dense subset of
$\Gr(1,\C^2) \cong \bP^1$.
Applying~\cref{lem:ortho},
we obtain
\[
    2r \leq 3.
\]
Since $0\neq v(z) = \Phi_2(z) \in S_E$ for every $z \neq 0$,
we conclude that
\begin{equation}
    S_{\C z} = \C v(z).
\end{equation}
Consequently, $\phi(z,0) = h(z) v(z)$ for some scalar function $h$. 
The components of $v$ have no common zero away from the origin, 
so $h$ is holomorphic in a punctured neighborhood of the origin. 
Hartogs' extension theorem extends $h$ across the origin, and 
comparison of the quadratic homogeneous terms gives $h(0) = 1$.
\end{proof}

\section{The Affine Denominator}
\label{sec:denominator}

Noting that $h(0) \neq 0$, 
we apply~\cref{lem:ortho} a second time to show that $h^{-1}$ is affine.

Let $\widehat F \colon \C^4 \to \C^7$
be a reduced homogeneous polynomial lift of $F_p$.
Equip $\C^4$ with the nondegenerate Hermitian form
\begin{equation}
    \inner{Z, Z'} = \frac{w \bar s' - s \bar w'}{2i} - z \cdot \bar z',
    \qquad Z = (z, w, s), \quad Z' = (z', w', s'),
\end{equation}
where $s = 1$ is the affine chart, and 
$\C^7$ with the form given by the same formula.

The use of a reduced homogeneous lift together with the complexified sphere identity, 
restricted to projective lines, 
follows the framework
of \textcite[Sections~2 and~3]{hu-2026-sharp} for maps from
$\B_2$ to $\B_4$.
There, the points orthogonal to a given point of $\bP^2$ form a line.
Here, we use instead that the orthogonal complement of a line in $\bP^3$
is again a line, which allows us to apply \cref{lem:ortho}.

For every $E \in \Gr(2, \C^4)$,
put
$
    U_E :=
    \Span_\C \set{\widehat F(Z) \suchthat Z \in E}
    \subset \C^7
$.

\begin{lemma}
\label{lem:dim}
     For every $E \in \Gr(2,\C^4)$, the space 
     $U_E$ has dimension at most $3$.
\end{lemma}

\begin{proof}
After clearing denominators, \cref{eq:basic} says that
$\inner{\widehat F(Z), \widehat F(Z')}$ 
vanishes on a nonempty open subset of
$\set{\inner{Z, Z'} = 0}$.
Since this hypersurface is irreducible in the variables $(Z, \bar Z')$, we get
\begin{equation}
    \inner{Z, Z'} = 0
    \implies
    \inner{\widehat F(Z),\widehat F(Z')} = 0.
\end{equation}
Since $E \perp E^\perp$, we obtain
\[
    U_E \perp U_{E^\perp}.
\]
Set
$
    m := \max_{E \in \Gr(2,\C^4)}
    \dim_\C U_E.
$
The dimension of $U_E$ is the rank of the coefficient
matrix of the restriction $\widehat F|_E$.
Since the entries of this matrix depend algebraically
on the local coordinates of $E$, the maximum rank
is attained on a nonempty Zariski-open subset of
$\Gr(2, \C^4)$.
Applying \cref{lem:ortho}
once again, we obtain
$
    2m \leq 7
$,
and hence 
\begin{equation}
    m \leq 3.
\end{equation}
Equivalently, the image of every projective line, 
wherever defined, is contained in a projective plane.
\end{proof}

Now we can prove the degree bound on $\phi(z, 0)$.

\begin{proposition}
    The function $1/h$ is affine near $0$.
\end{proposition}

\begin{proof}
The restriction of $v$ to a line through the origin has proportional components. 
To exploit the full dimension estimate of \cref{lem:dim}, 
we therefore consider affine lines avoiding the origin.
Fix $\alpha \in \C$ and consider the affine line
\begin{equation}
    L_\beta : \quad 
    z_1 = \tau, \qquad
    z_2 = \alpha\tau + \beta, \qquad 
    w = 0,
\end{equation}
where $\beta \neq 0$ is sufficiently small. 
Write
\[
    h_\beta(\tau) := h(\tau, \alpha\tau + \beta),
    \quad q := h^{-1},
    \quad q_\beta := h_\beta^{-1}.
\]
Restricting $F_p$ to the line $L_\beta$, we obtain
\[
\begin{aligned}
    f_1 &= \tau,\\
    f_2 &= \alpha\tau + \beta,\\
    \phi_{11} &= \mu_{11} \tau^2 h_\beta(\tau),\\
    \phi_{12} &= \mu_{12} \tau(\alpha\tau+\beta) h_\beta(\tau),\\
    \phi_{22} &= \mu_{22} (\alpha\tau+\beta)^2 h_\beta(\tau).
\end{aligned}
\]
Since $\beta \neq 0$, 
the polynomials $\tau$ and $\alpha\tau + \beta$ form a basis of $\C[\tau]_{\leq 1}$. 
Their symmetric products therefore form a basis of $\C[\tau]_{\leq 2}$. 
Consequently,
\[
    \Span_\C \set{\phi_{11},\phi_{12},\phi_{22}}
    = h_\beta \C[\tau]_{\leq 2},
\]
which has dimension three.

On the other hand, let $E \in \Gr(2,\C^4)$ be the plane
corresponding to $L_\beta$. 
The components of $\widehat F|_E$ span a space whose
dimension is the row rank of the coefficient matrix of $\widehat F|_E$. 
This equals its
column rank, $\dim_\C U_E \leq m \leq 3$. 
Dividing by the denominator, which is
nonzero near $0$, we see that the coordinate functions of $F_p|_{L_\beta}$,
together with the constant function $1$, span a space of dimension at most three.

This span contains the three-dimensional space $h_\beta \C[\tau]_{\leq 2}$, 
so the two are equal. 
Since it also contains $1$ and $f_1 = \tau$, we get
\[
    1, \tau\in h_\beta \C[\tau]_{\leq 2}.
\]
Hence
$
    q_\beta, 
    \tau q_\beta
    \in \C[\tau]_{\leq 2}
$,
and therefore
$
    q_\beta \in \C[\tau]_{\leq 1}
$.

For each fixed $\alpha$, we have shown that
\[
    (\partial_{z_1} + \alpha\,\partial_{z_2})^2 q(z) = 0
\]
for all $z$ near $0$ with $z_2 \neq \alpha z_1$, 
and hence for all $z$ near $0$ by continuity. 
Taking $\alpha = 0, 1, -1$, we find a common neighborhood of $0$ on which
$q_{z_1 z_1} = q_{z_1 z_2} = q_{z_2 z_2} = 0$. 
Hence $q$ is affine, and since $q(0) = 1$,
\begin{equation}
    h^{-1}(z) = q(z) = 1 + \ell_1(z)
\end{equation}
with $\ell_1$ linear.
\end{proof}

Combining the scalar factorization with the preceding degree estimate for the denominator, 
we obtain
\begin{equation}
    F_p(z, 0) 
    = (f(z, 0), \phi(z, 0), g(z, 0))
    = \left(z, \frac{v(z)}{1 + \ell_1(z)}, 0\right) \\
    = \frac{(z (1 + \ell_1(z)), v(z), 0)}{1 + \ell_1(z)},
\end{equation}
so that
$\deg F_p|_{Q_0} \leq 2$.
Since $p$ was an arbitrary point in the open set of maximum geometric rank, 
\cref{prop:segre-degree} yields $\deg F \leq 2$.
This proves the degree bound of our main theorem.

\section{Classification}
\label{sec:classification}

If $\deg F = 1$, then $F$ is spherically equivalent
to the linear embedding map $D_1$.
If $\deg F = 2$, then by the classification of Lebl~\cite{lebl-2011-normal},
$F$ is spherically equivalent to a monomial map of the following form, 
with a unique ordered triple $t = (t_1,t_2,t_3)$.
\begin{equation}
    P_t \colon (z_1, z_2, z_3) \mapsto
    ((\sqrt{t_j} z_j)_{1 \leq j \leq 3}, (\sqrt{1 - t_j} z_j^2)_{1 \leq j \leq 3}, (\sqrt{2 - t_j - t_k} z_j z_k)_{1 \leq j < k \leq 3})
\end{equation}
with $t \neq (1, 1, 1)$ and 
$0 \leq t_1 \leq t_2 \leq t_3 \leq 1$.
Since distinct nonconstant monomials together with the constant function $1$ are linearly independent,
the minimum target dimension of $P_t$ equals the number $N(t)$ of its nonzero components.
It is invariant under spherical equivalence, so it is at most 6.

Put $N_1 = \# \set{j \suchthat t_j = 1} \leq 2$ and 
$N_2 = \# \set{j \suchthat 0 < t_j < 1}$, 
and notice that there are
$N_1 + N_2$ nonzero linear terms, 
$3 - N_1$ nonzero quadratic terms, and
$3 - \binom{N_1}{2}$ nonzero mixed quadratic terms.
This gives us
\begin{equation}
    N(t) 
    = 6 + N_2 - \binom{N_1}{2}.
\end{equation}
Now,
$N(t) \leq 6$ forces
$N_2 \leq \binom{N_1}{2}$, 
so that the only possibilities
after adding zero components are
\begin{enumerate}
    \item 
$N_1 = 2, N_2 \in \set{0, 1}$: 
$t = (s, 1, 1)$ with $0 \leq s < 1$, giving us $D_s$ after a possible permutation,
    \item 
$N_1 = 1, N_2 = 0$: 
$t = (0, 0, 1)$, giving us $W_{3, 2}$,
    \item 
$N_1 = 0, N_2 = 0$: 
$t = (0, 0, 0)$, giving us $H_2$.
\end{enumerate}
The uniqueness of $s$ and the inequivalence of the three types 
follow from the uniqueness of the ordered parameters in Lebl's classification and 
the invariance of degree under spherical equivalence.
This completes the proof of the main result, \cref{thm:b3b6}.

\begin{remark}
\label{rem:b3b7}
    For maps of geometric rank two, 
    the proof of the degree bound uses
    the target dimension only through $2r \leq 3$ and $2m \leq 7$. 
    For maps from
    $\B_3$ to $\B_7$, these become $2r \leq 4$ and $2m \leq 8$, which allow $r = 2$ and $m = 4$. 
    Neither the scalar factorization nor the affine denominator then follows, so a new idea is needed.
\end{remark}

\printbibliography

\end{document}